\documentclass[smallextended,referee,envcountsect,]{svjour3}
\smartqed

\begin{document}

\title{Value Estimation of a Pursuit-Evasion Differential Game}


\author{Jamilu Adamu$^{1,2}$. Abbas Ja'afaru Badakaya$^{2}$. Mehdi Salimi$^{3,\diamondsuit}$}
\authorrunning{ Jamilu, A. et al. }
\institute{Jamilu Adamu,    \at
              jamiluadamu88@fugashua.edu.ng 
           \and
              Abbas Ja'afaru Badakaya \at
              ajbadakaya.mth@buk.edu.ng 
            \and
             Mehdi Salimi  \at
              mehdi.salimi@kpu.ca
              \and
 \begin{itemize}
 \item[$1$] Department of Mathematics, Federal University Gashua, P.M.B. 1005, Gashua, Yobe State, Nigeria.
 \item[$2$] Department of Mathematical Sciences, Bayero University Kano, P.M.B. 3011, Kano State, Nigeria.
 \item[$3$] Mathematics Department, Kwantlen Polytechnics University, BC, Canada. 
 \item[$\diamondsuit$] Corresponding author.
 \end{itemize}}
 \date{Received: date / Accepted: date}

\maketitle

\begin{abstract}
In this paper, we analyze a pursuit-evasion scenario within the framework of differential games, where the movements of the autonomous agents are governed by a system of ordinary differential equations. The optimal-time admissible control functions for each agent are defined, and the interaction is formulated as a two-player zero-sum differential game. The value of the game is characterized through a payoff functional that reflects distance maximization or minimization. The game model considered in this paper arises naturally in several real-life systems in which one agent (the pursuer) must react quickly while the other agent (the evader) must manage limited resources over time. We provide sufficient conditions under which evasion is possible and under which pursuit is completed. Consequently, the optimal-time strategies of the agents are constructed, and the value of the game is determined explicitly.
\end{abstract}


\section{Introduction}
Differential games are a special class of problems in dynamical systems that study strategic interactions between two or more dynamic agents with conflicting objectives, each striving to achieve its own goal. Since the pioneering work of Isaac on differential games \cite{Isaacs1965}, the theory has evolved from its early focus on military pursuit-evasion problems to a wide range of applications, including engineering, management science, aeronautics, biology, economics, and operations research, to name just a few \cite{Alphern 2011,Basar 1999,Jang 2005,Marz 1972,Morrow 1994,Yeung 2006}.\\
 
\noindent A typical differential game is  formulated as a system of differential equations of the form:
\begin{equation}
\frac{dx}{d\tau}=f(\tau,x(\tau),a(\tau),b(\tau)) ,\ x(\tau_{0})=x_{0} , \ \tau\in[\tau_{0},T],
\end{equation}
with the payoff function
\begin{equation} \label{payoff}
P(a(\tau),b(\tau))=H(T,x(T))+\int_{\tau_{0}}^{T}G(\tau,a(\tau),b(\tau))d\tau,
\end{equation}
where $x(\tau)\in \Omega\subseteq R^{n}$ represents the state of the game (other spaces such as $l_{2}$ and $ l_{\infty}$ can host the state variable), $f(\cdot)$ determines the dynamics of the system, $a(\tau)$ and $b(\tau)$ denote the control functions of the players. $H(\cdot)$ is the payoff at the terminal time $T$  called terminal payoff while $G(\cdot)$ accounts for a running cost called integral payoff. Differential games may be broadly classified according to the structure of the payoff functional into pursuit differential game, evasion differential game, and pursuit-evasion differential game. In a pursuit differential game, the payoff is formulated so that the pursuer seeks to reduce the capture time or terminal separation distance. In an evasion differential game, the payoff is designed so that the evader seeks to maximize the survival time or maintain a prescribed safe distance. In a pursuit-evasion differential game, the payoff reflects directly opposing objectives: the pursuer aims to minimize the payoff, whereas the evader aims to maximize it, \cite{Berkovit 1985,Isaacs1965}.\\

\noindent Each player applies an admissible control function to drive the system from their initial states toward desired terminal outcomes (capture or escape), while satisfying prescribed control constraints. These constraints are commonly classified into geometric constraints, which impose pointwise bounds on the instantaneous control magnitude or direction (e.g., $\vert a(\tau) \vert \leq \rho$) for all $\tau\geq 0,$ \cite{Ibragimov 2005,Ibragimov 2025}, and integral constraints, which reflect limitations on the total control effort or energy resources available over the game horizon (e.g., $\int_{0}^{T}\vert b(\tau)\vert^{2}d\tau \leq \sigma^{2}$). Such constraints determine the feasible maneuvering capabilities of each player and strongly influence the optimal pursuit and evasion strategies, \cite{A. J. 2022,Ibragimov 2009,Ibragimov 2023,Kazimirova 2024,Salimi 2019}.\\

\noindent Modern differential game problems in areas such as robotics and medicine incorporate numerous practical considerations into their formulations, necessitating the introduction of additional types of constraints, including component-wise constraints \cite{Ibragimov 2023}, mixed constraints \cite{A. J. 2024,Ibragimov 2025,Salimi 2015,B. Samatov 2023}, Gronwall-type constraints \cite{Rilwan 2023,J. Rilwan 2023,B. Samatov 2020}, Lagenhop constraints \cite{I. Ibragimov 2025} and so on. Pursuit-evasion differential games under various types of constraints have attracted considerable attention from researchers, leading to many fundamental theoretical results.\\
   
\noindent The growing interest in multi-agent pursuit-evasion scenarios has further enriched the field. Significant progress has been made in understanding games involving multiple pursuers and evaders. For example, Enrique Garcia and co-authors \cite{E. Garcia 2020} investigated optimal strategies for multi-player reach-avoid games in three-dimensional space. Related studies by Ibragimov and co-authors have examined evasion from multiple pursuers under various integral and mixed control constraints, establishing sharp conditions for capture and evasion \cite{Ibragimov 2023}. Further generalizations have been achieved by incorporating mixed constraints and allowing multiple capture events. In \cite{Ibragimov 2025}, the authors analyzed a differential game with mixed geometric and integral control constraints and investigated the phenomenon of multiple capture, providing new insights into cooperative behaviour among pursuers. Collectively, these contributions highlight the richness of pursuit-evasion differential games with constrained controls and motivate further research toward unified frameworks capable of accommodating different types of constraints.\\

\noindent A pursuit-evasion differential game in which a countable number of pursuers chase a single evader in the space $l_{2}$ was studied in \cite{Salimi 2019}. The players follow simple-motion dynamics, and their control functions satisfy integral constraints. The value of the game was determined, and optimal strategies for the players were constructed. The corresponding problem with geometric control constraints was subsequently investigated in \cite{Ibragimov 2005}.\\

\noindent Motivated by these developments, in the present paper we solve a pursuit problem and an evasion problem, and then determine the value of the corresponding pursuit-evasion differential game. Geometric constraints are imposed on the controls of the pursuers, whereas an integral constraint is imposed on the control of the evader. To the best of our knowledge, the game model considered in this paper has not previously been studied in the literature. Such models arise naturally in several real-life systems in which the pursuer must react quickly, whereas the evader must manage limited resources over time. For instance, in missile guidance and air defense systems, the interceptor must react rapidly within its maneuverability limits, while the evader must allocate its finite energy optimally over time to avoid interception.   

\section{Formulation of the problem} 
Let the players $p_{j}, \ j \in J=\lbrace 1,2,\dots,m \rbrace $ and $e$ denote $m$ pursuers and a single evader, respectively, whose dynamics are governed by the following system:
\begin{equation}\label{J1}
\left\{ \begin{array}{ll}
 \frac{dp_{j}}{d\tau} = a_{j}(\tau), & p_{j}(0) = p_{j0}, \\ \\
 
 \frac{de}{d\tau} = \  b(\tau), & e(0) = e_{0},
\end{array} \right.
\end{equation}
where $p_{j0}, e_{0},p_{j}(\tau),e(\tau),a_{j}(\tau),b(\tau) \in l_{2}$, $a_{j}(\tau)=(a_{j1}(\tau),a_{j2}(\tau),\dots)$ and $b(\tau) = (b_{1}(\tau),b_{2}(\tau), \dots)$ denote the control functions of the pursuer $p_{j}$ and the evader $e$, respectively.

\begin{definition}(Admissible Control of the pursuer $p_{j}$)\\
A control function $a_{j}(\tau) = (a_{j1}(\tau),a_{j2}(\tau), \dots)$ whose coordinates are Borel measurable and satisfy the constraint  
\begin{equation}\label{J2}
||a_{j}(\tau)|| \leq \alpha_{j}, \ \ \tau\geq 0,
\end{equation}
is called an admissible control of the player $p_{j},$  where $ \alpha_{j} > 0 $ denotes the maximal speed of the player $p_{j}$.
\end{definition}

\begin{definition}(Admissible Control of the evader $e$)\\
A control function $b(\tau) = (b_{1}(\tau),b_{2}(\tau),  \dots)$ whose coordinates are Borel measurable is called an admissible control if it satisfies the constraint 
\begin{equation}\label{J3}
\int_{0}^{\theta}||b(\tau)||^{2}d\tau \leq \beta^{2},
\end{equation}
 where $ \beta > 0 $ denotes the maximum available energy of the player $e$. 
\end{definition}
Define the sets 
$$ A_{j}(\alpha)= \left\lbrace  a_{j}=(a_{j1}, a_{j2}, \dots )\in l_{2}:||a_{j}(\tau)|| \leq \alpha_{j}, \ \ \tau\geq 0  \right\rbrace,$$ and 
$$ B(\beta)= \left\lbrace  b=(b_{1}, b_{2}, \dots )\in l_{2}:\int_{0}^{\theta}||b(\tau)||^{2}d\tau \leq\beta^{2} \right\rbrace .  
$$
\begin{flushleft}
\begin{remark}
 $A_{j}(\alpha)$ and $B(\beta)$ denote the set of all admissible controls of the players $p_{j}$ and $e$, respectively. The constraints (\ref{J2}) and (\ref{J3}) are respectively called geometric and integral constraints. 
\end{remark}
 \end{flushleft}  
\noindent Let the players $p_{j}$ and $e$ choose admissible control $a_{j}(\cdot)$ and $b(\cdot)$,  respectively, then by means of equation (\ref{J1}), the states $ p_{j}(\tau), e(\tau) \in l_{2}$ generate the trajectories of motion of the players as follows: 
\begin{equation}\label{J5}
 p_{j}(\tau) = p_{j0} + \int_{0}^{\tau}a_{j}(s)ds,
\end{equation}
\begin{equation}\label{J6}
 e(\tau)  =  e_{0} + \int_{0}^{\tau}b(s)ds.
\end{equation}
\noindent Let $ H(y_{0},r)=\left\lbrace y \in l_{2}:\Vert y- y_{0} \Vert \leq  r \right\rbrace$ and $S(y_{0},r)=\left\lbrace y \in l_{2}:\Vert y- y_{0} \Vert = r \right\rbrace$
denote the ball and sphere, respectively, in the space $l_{2}$ with center $y_{0}$ and radius $r$. We now give some useful definitions.
\begin{definition} 
A closed ball $H_{j}\left( p_{j0},\alpha_{j}\theta\right) $ is called the attainability domain of the pursuers $p_{j}$ from the initial state $p_{j0}$ at the time $\tau=0$ to any given time $\tau=\theta,$ if the following conditions are satisfied.
\begin{itemize}\label{D3}
\item[(a)] $\Vert p_{j}(\theta)- p_{j0} \Vert \leq \alpha_{j}\theta,$
\item[(b)] For all $\tilde{p} \in H_{j}\left( p_{j0},\alpha_{j}\theta\right) $, there exist $a_{j}(\cdot) \in A_{j}(\alpha)$ such that $p_{j}(\theta)=\tilde{p}.$
\end{itemize}
\end{definition}
This is due to the estimate
\begin{equation} \label{Domain p}
\Vert p_{j}(\theta)- p_{j0} \Vert = \left\Vert \int_{0}^{\theta}a_{j}(s)ds \right\Vert \leq  \int_{0}^{\theta}\Vert a_{j}(s)\Vert ds \leq \alpha_{j}\theta.
\end{equation}
On the other hand, for each $j \in J,$ the player $p_{j}$ can reach any point $\tilde{p} \in H_{j}\left( p_{j0},\alpha_{j}\theta\right) $ with the admissible controls $a_{j}(\tau)=\frac{\tilde{p}-p_{j0}}{\theta}, \ \ 0\leq \tau \leq \theta,$ which imply $p_{j}(\theta)=\tilde{p}.$
\begin{definition}\label{D4}
The closed ball $H\left( e_{0},\beta\sqrt{\theta}\right) $ is called the attainability domain of the evader $e$ from the initial state $e_{0}$ at time $\tau=0$ to any given time $\tau=\theta$ if the following conditions are satisfied.
\begin{itemize}
\item[(a)] $\Vert e(\theta)- e_{0} \Vert \leq \beta\sqrt{\theta},$
\item[(b)] For arbitrary $\tilde{e} \in H\left( e_{0},\beta\sqrt{\theta}\right) $, there exist $b(\cdot) \in B(\beta)$ such that $e(\theta)=\tilde{e}.$
\end{itemize}
\end{definition}
Indeed, by Cauchy-Schwartz inequality we have
$$\Vert e(\theta)- e_{0} \Vert = \left\Vert \int_{0}^{\theta} b(s) ds\right\Vert \leq \left( \int_{0}^{\theta}1^{2}ds \right)^{\frac{1}{2}}\left(\int_{0}^{\theta}\Vert b(s)\Vert^{2}ds \right)^{\frac{1}{2}}\leq\beta\sqrt{\theta}.$$
Hence, $e(\theta)\in H\left( e_{0},\beta\sqrt{\theta}\right).$ Next it can be easily shown that the player $e$ can reach any point $\tilde{e} \in H\left( e_{0},\beta\sqrt{\theta}\right)$. Indeed, if the player $e$ uses the control $b(\tau)=\frac{\tilde{e}-e_{0}}{\theta}\in B(\beta)$, then it follows that
$$ e(\theta)=e_{0}+\int_{0}^{\theta}b(\tau)d\tau=e_{0}+\int_{0}^{\theta}\frac{\tilde{e}-e_{0}}{\theta}d\tau=\tilde{e},  $$   
meaning that any point $\tilde{e} \in H\left( e_{0},\beta\sqrt{\theta}\right)$ is reachable by the player $e$.
\begin{remark} 
The attainability domain of the pursuer (evader) is the set of all positions that the pursuer (evader) can reach from its initial state by using admissible controls up to time $\tau=\theta$.
\end{remark}

\noindent \textbf{Game Description}
In what follows, we will call the game problem in which the players' dynamics are given by (\ref{J1}), and the controls $a_{j}(\cdot)$ and $b(\cdot)$ satisfy the constraints (\ref{J2}) and (\ref{J3}), respectively, the game $G^{\ast}$. This paper is dedicated to solving the following problems: \\  
\noindent \textbf{Problem 1.} Pursuit problem: Construct an admissible strategy for the pursuers and find a sufficient condition that guarantees the capture of the evader within the time interval $(0,\theta]$.\\
\noindent \textbf{Problem 2.} Evasion problem: Construct an admissible strategy for the evader and find a sufficient condition that guarantees escape over the time interval $[0,\infty)$.\\
\noindent \textbf{Problem 3.} Determine the value of the game $G^{\ast}$.

\section{Pursuit Problem and Its Solution}

Here we consider the game $G^{\ast}$ with $j\in J=\{1\}$, where the objective of the player $p$ is to achieve the equality $p(\tau)=e(\tau)$ on the time interval $(0,\theta]$, whereas the objective of the player $e$ is the opposite. The question is: under what conditions does the player $p$ achieve its objective? To answer this question, we define the following set in the space $l_{2}$.\\
  
Let $$Q=\left\{q\in l_{2}:2\langle e_{0}-p_{0},q\rangle\leq \theta^{2}\left(\alpha^{2}-\frac{\beta^{2}}{\theta}\right)+\left|\left|e_{0}\right|\right|^{2}-\left|\left|p_{0}\right|\right|^{2}\right\}.$$   
\\ \noindent \textit{\textbf{Construction of the pursuer's strategy:}}\\
 Let $b(\cdot)\in B(\beta)$ be arbitrary and satisfy
 $$
 w(\tau)=\int_{0}^{\tau}b(s)\,ds<\infty.
 $$
 Let $\theta>0$ be an arbitrary fixed number, and let $(0,\theta]$ be a finite interval in $R$. Suppose that, at the current time $\tau$, the player $p$ knows the initial positions $p_{0}$ and $e_{0}$, as well as the control function $b(\cdot)\in B(\beta)$. We consider a pursuit problem in which the player $p$ employs a strategy, while the player $e$ uses an arbitrary admissible control $b(\cdot)\in B(\beta)$. We now define the strategy of the pursuer.
\begin{definition}
A function $\tilde{a}(\tau,p_{0},e_{0},b(\cdot))$, $\tilde{a}:(0,\theta]\times l_{2}\times l_{2}\times l_{2}\rightarrow l_{2}$, is called a strategy of the player $p$ if the following conditions are satisfied.

\begin{itemize}
\item[(a)] $\tilde{a}(\tau,p_{0},e_{0},b(\cdot))$ is a Borel measurable function in $b,\ b \in B(\beta)$.
\item[(b)] $\tilde{a}(\tau,p_{0},e_{0},b(\cdot)) \in A(\alpha)$ for arbitrary $b(\cdot) \in B(\beta)$ on some time interval $(0,\theta]$
\item[(c)] System  (\ref{J1}) with $a=\tilde{a}(\tau,p_{0},e_{0},b(\cdot))$ has a unique solution $(p(\cdot),e(\cdot))$, with $p(\cdot),e(\cdot) \in C(0,\theta, l_{2})$,
for arbitrary $e(\cdot) \in B(\beta)$, where $C(0,\theta, l_{2})$ is the space of functions $\sigma(\tau) \in l_{2}$ such that $\sigma(\tau)$ is continuous in the norm of $l_{2}$ and the coordinates $\sigma_{1}(\tau),\sigma_{2}(\tau),\dots $ are absolutely continuous functions.
\end{itemize}
\end{definition}
Let the strategy of the player $p$ be defined by
\begin{equation}\label{JJJ}
a(\tau) = \frac{e_{0} - p_{0}}{\theta} + \frac{w(\theta)}{\theta}, \ \ \ 0< \tau \leq \theta .
\end{equation}
\begin{lemma} \label{J52}
If $e(\theta)\in Q$, then strategy (\ref{JJJ}) satisfies the  inclusion $a(\tau) \in A(\alpha)$ for arbitrary $b \in B(\beta)$ on some time interval $(0,\theta]$. 
\end{lemma}
\begin{proof}
Since $e(\theta)\in Q$, we have
\begin{equation}\label{J53}
2\langle e_{0}-p_{0},e(\theta)\rangle\leq\theta^{2}\left(\alpha^{2}-\frac{\beta^{2}}{\theta}\right)+||e_{0}||^{2}-||p_{0}||^{2}.
\end{equation}
Therefore, in accordance with the inequality (\ref{J53}) and using (\ref{J6}), we get the following estimation:
\begin{eqnarray} \label{J60}
2\left\langle e_{0}-p_{0},\int_{0}^{\theta}b(s)ds\right\rangle 
&=& 2\langle e_{0}-p_{0},e(\theta)-e_{0}\rangle \nonumber\\
&=& 2\langle e_{0}-p_{0},e(\theta)\rangle-2\langle e_{0}-p_{0},e_{0}\rangle \nonumber\\
&=& 2\langle e_{0}-p_{0},e(\theta)\rangle-2||e_{0}||^{2}
+2\langle p_{0},e_{0}\rangle \nonumber\\
&\leq & \theta^{2}\left(\alpha^{2}-\frac{\beta^{2}}{\theta}\right)
+||e_{0}||^{2}-||p_{0}||^{2}-2||e_{0}||^{2}
+2\langle p_{0},e_{0}\rangle \nonumber\\
&\leq & \theta^{2}\left(\alpha^{2}-\frac{\beta^{2}}{\theta}\right)
-||e_{0}-p_{0}||^{2}. 
\end{eqnarray}
According to (\ref{JJJ}), and using (\ref{J60}), we have
\begin{eqnarray}
||a(\tau)||^{2} &=&\left|\left|\frac{e_{0}-p_{0}}{\theta}
+ \frac{w(\theta)}{\theta}\right|\right|^{2} \nonumber\\
& =& \left|\left|\frac{e_{0}-p_{0}}{\theta}\right|\right|^{2}
+ \left|\left|\frac{w(\theta)}{\theta}\right|\right|^{2}
+2\left\langle\frac{e_{0}-p_{0}}{\theta},\frac{w(\theta)}{\theta}\right\rangle \nonumber\\
& = &\frac{\left|\left|e_{0}-p_{0}\right|\right|^{2}}{\theta^{2}}
+ \frac{1}{\theta^{2}} \left|\left| \int_{0}^{\theta} b(\tau)d\tau\right|\right| ^{2}
+\frac{2}{\theta^{2}}\left\langle e_{0}-p_{0},\int_{0}^{\theta} b(\tau)d\tau\right\rangle \nonumber\\ 
& \leq & \frac{\left|\left|e_{0}-p_{0}\right|\right|^{2}}{\theta^{2}}
+\frac{1}{\theta^{2}} \left( \beta\sqrt{\theta}\right) ^{2}
+\frac{1}{\theta^{2}}\left( \theta^{2}\left(\alpha^{2}-\frac{\beta^{2}}{\theta}\right)
-||e_{0}-p_{0}||^{2}\right) \nonumber\\
&=&\alpha^{2}. \nonumber
\end{eqnarray}
Thus, the inclusion $a(\tau) \in A(\alpha)$ holds for arbitrary $b(\tau) \in B(\beta)$.
\end{proof}

\begin{definition}
We say that pursuit can be completed in the game $G^{\ast}$ at the time $\tau=\theta$, if there exists $a_{j}(\tau) \in A_{j}(\alpha), \ j \in J=\lbrace 1,2,\cdots,m \rbrace$ such that the relation $p_{j}(\theta)=e(\theta)$ holds for any $b(\tau) \in B(\beta)$ of the evader.
\end{definition}
 The following theorem provides a sufficient condition for the completion of pursuit.
\begin{theorem}\label{TRM1}
Let $e(\theta)\in Q$ in the game $G^{\ast}$. Then strategy (\ref{JJJ}) guarantees catching the evader on the time interval $(0, \theta ] $.
\end{theorem}
\begin{proof}
	
Suppose that the player $p$ applies strategy (\ref{JJJ}), then by Lemma (\ref{J52}) clearly the inclusion $a(\tau) \in A(\alpha)$ holds for any $b(\tau) \in B(\beta)$. Hence, strategy (\ref{JJJ}) is admissible. Next, we show that $p(\theta)=e(\theta)$. Indeed, this follows from (\ref{J5}) and (\ref{JJJ}).
\begin{eqnarray}
p(\theta) &=& p_{0}+\int_{0}^{\theta}\left(\frac{e_{0} - p_{0}}{\theta} + \frac{w(\theta)}{\theta}\right)d\tau \nonumber\\
&=& p_{0}+\int_{0}^{\theta}\left(\frac{e_{0}-p_{0}}{\theta}\right)d\tau
+\frac{1}{\theta}\int_{0}^{\theta}w(\theta)d\tau \nonumber\\
&=& e_{0}+w(\theta)=e_{0}+ \int_{0}^{\theta}b(\tau)d\tau=e(\theta). \nonumber
\end{eqnarray}
Thus $p(\theta)=e(\theta)$. This completes the proof of the theorem.
\end{proof}
\section{Evasion Problem and its solution}
Here we consider the game $G^{\ast}$ with one pursuer and one evader. We say that evasion is successful on the time interval $[0,\infty )$ if there exists a strategy $b(t) \in B(\beta)$ for the evader, such that the relation $p(\tau)\neq e(\tau)$, for all  $\tau\geq 0$ holds for any control $a(\cdot) \in A(\alpha)$ of the pursuer.

\begin{definition}
A function $\tilde{b}(\tau,p_{0},e_{0},a(\cdot))$, $\tilde{b}:[0,\infty) \times l_{2} \times l_{2} \times l_{2}\rightarrow l_{2},$ is called the strategy  of the  evader if the following conditions are satisfied.
\begin{itemize}
\item[(a)] $\tilde{b}(\tau,p_{0},e_{0},a(\cdot))$ is a Borel measurable function in $a, \ a\in A(\alpha)$.
\item[(b)] $\tilde{b}(\tau,p_{0},e_{0},a(\cdot)) \in B(\beta)$ for arbitrary $a(\cdot) \in A(\alpha)$ on some time interval $[0,\infty).$
\item[(c)] System  (\ref{J1}) with $b=\tilde{b}(\tau,p_{0},e_{0},a(\cdot))$ has a unique solution $(p(\cdot),e(\cdot))$, with $p(\cdot),e(\cdot) \in C(0,\tau, l_{2})$,
for arbitrary $e(\cdot) \in B(\beta)$, where $C(0,\tau, l_{2})$ is the space of functions $\sigma(\tau) \in l_{2}$ such that $\sigma(\tau)$ is continuous in the norm of $l_{2}$ and the coordinates $\sigma_{1}(t),\sigma_{2}(\tau),\dots $ are absolutely continuous functions.
\end{itemize}
\end{definition}
 \noindent \textit{\textbf{Construction of the evader's strategy:}}\\
Let $p_{0}\neq e_{0}$, $\varrho=\frac{p_0-e_0}{||p_0-e_0||}$ and $\Lambda=\beta^{2}-\theta\alpha^{2}\geq 0$; define 
\begin{equation}\label{P11}
\Delta(\tau)=\langle a(\tau),\varrho\rangle + \left( \frac{\Lambda}{\theta}+\langle a(\tau),\varrho\rangle^{2}\right)^{\frac{1}{2}},
\end{equation}
where $\langle a(\tau),\varrho\rangle$ denotes the scalar product of the vectors $a(\tau)$ and $\varrho$ in $l_{2}$. It is easy to see that the function (\ref{P11}) is well-defined, continuous, and non-negative for all $a(\cdot)\in A(\alpha)$. We define a strategy of the evader as follows:  
\begin{equation}\label{PS2}
b(\tau) = \left\{\begin{array}{ll}
a(\tau)-\varrho\Delta(\tau), & 0 \le \tau \le \theta\\
0,   &  \tau > \theta.  
\end{array}\right.
\end{equation}
\begin{lemma}\label{LL2}
If the evader chooses strategy (\ref{PS2}), then the inclusion $b(\tau) \in B(\beta)$ holds for arbitrary $a(\tau) \in A(\alpha)$, $\tau \geq 0$.
\end{lemma}
\begin{proof}
Let the assumptions of the lemma hold. Then we have
\begin{eqnarray}\label{PS3}
||b(\tau)||^{2} &=&\left|\left|a(\tau)-\langle a(\tau),\varrho\rangle \varrho - \varrho\left( \frac{\Lambda}{\theta} +\langle a(\tau),\varrho\rangle^{2}\right)^{\frac{1}{2}} \right|\right|^{2} \nonumber\\
&=&\left|\left|a(\tau)-\langle a(\tau),\varrho\rangle \varrho \right|\right|^{2}+\frac{\Lambda}{\theta}+\langle a(\tau),\varrho\rangle^{2} \nonumber\\
&-& 2\left\langle a(\tau)-\langle a(\tau),\varrho\rangle \varrho , \varrho\left( \frac{\Lambda}{\theta} +\langle a(\tau),\varrho\rangle^{2}\right)^{\frac{1}{2}}\right\rangle \nonumber\\
&=& \left|\left|a(\tau)\right|\right|^{2}-\langle a(\tau),\varrho\rangle^{2}
+\frac{\Lambda}{\theta}+\langle a(\tau),\varrho\rangle^{2} \nonumber\\
&=& \left|\left|a(\tau)\right|\right|^{2}+\frac{\Lambda}{\theta}.
\end{eqnarray}
By (\ref{J2}) and (\ref{PS3}), we get 
\begin{eqnarray}
\int_{0}^{\theta}||b(\tau)||^{2}d\tau &=& \int_{0}^{\theta}\left( \left|\left|a(\tau)\right|\right|^{2}+\frac{\Lambda}{\theta}\right) d\tau \nonumber\\
&=& \int_{0}^{\theta}\left|\left|a(\tau)\right|\right|^{2}d\tau
+\int_{0}^{\theta}\frac{\Lambda}{\theta}d\tau \nonumber\\
& \leq & \theta\alpha^2 + \Lambda \nonumber\\
& = & \beta^{2}. \nonumber
\end{eqnarray}
Thus the inclusion $b(\cdot) \in B(\beta)$ holds for any $a(\tau) \in A(\alpha)$.
\end{proof}
The following theorem provides a sufficient condition for evasion to be possible.
\begin{theorem}\label{TRM2}
Let $e_{0}\neq p_{0}.$ If $\Lambda \geq 0$ then evader's strategy (\ref{PS2}) ensures 
$e(\tau)\neq p(\tau)$ for all $\tau \in [0,\infty)$ in the game $G^{\ast}$.
\end{theorem}
\begin{proof}
Suppose that the evader applies strategy (\ref{PS2}). Then, by Lemma (\ref{LL2}) clearly the inclusion $b(\tau) \in B(\beta)$ holds for any $a(\cdot) \in A(\alpha)$. This shows that strategy (\ref{PS2}) is admissible. Next, we show that the relation $p(\tau)\neq e(\tau)$ for all $\tau\geq 0$ holds if the evader applies strategy (\ref{PS2}). Indeed,  
\begin{eqnarray}\label{JJ6}
p(\tau)-e(\tau)&=& p_{0}-e_{0}+\int_{0}^{\tau}a(s)ds-\int_{0}^{\tau}b(s)ds \nonumber\\
&=& p_{0}-e_{0}+\int_{0}^{\tau}a(s)ds-\int_{0}^{\tau}\left( a(s)-\Delta(s)\varrho\right) ds \nonumber\\
&=& p_{0}-e_{0}+\int_{0}^{\tau} \Delta(s)\varrho ds \nonumber\\
&=& \varrho H(\tau),
\end{eqnarray}
where
$$
H(\tau):=\Vert p_{0}-e_{0}\Vert+\int_{0}^{\tau}\Delta(s)ds.
$$ 
Clearly, $H(0)=\Vert p_{0}-e_{0}\Vert > 0$, therefore the conclusion of Theorem (\ref{TRM2}) follows if we show that $H(\tau)\geq 0$ for all $\tau \geq 0$. Since $\Delta(s)\geq 0$, it follows that $\int_{0}^{\tau}\Delta(s)\,ds\geq 0$ for all $\tau\geq 0$ and hence $H(\tau)\geq 0$ for all $\tau \geq 0$. This completes the proof of the theorem. 
\end{proof}

\section{Value of the Game}
In this section, we construct optimal admissible strategies for the players and determine the value of the game. To this end, let the game duration, denoted by $\theta$, be fixed and the game payoff be defined as follows:
\begin{equation}\label{K}
K(\theta)=\inf_{j \in J}\Vert e(\theta)- p_{j}(\theta)\Vert .
\end{equation}  
The evader seeks to avoid being captured and to make $K(\theta)$ as large as possible, while the pursuer seeks to make $K(\theta)$ as small as possible.
 
\begin{definition}
The strategies $\hat{A}{j}$ of the players $p{j}$ are called optimal if the following condition holds:
\begin{equation}
G_{1}(\hat{A}_{j})=\inf_{A_{j}}\left( \sup_{b(\cdot)}K(\theta) \right) ,
\end{equation}
 where $A_{j}$ and $b(\cdot)$ denote an admissible strategy of the player $p_{j}$ and an admissible control of the player $e$, respectively.
\end{definition}

\begin{definition}
The strategy $\hat{B}$ of the player $e$ is called optimal if it satisfies the following condition:
\begin{equation}
G_{2}(\hat{B}) = \sup_{B}\left( \inf_{a_{j}(\cdot)}K(\theta) \right) ,
\end{equation}
where $a_{j}(\cdot)$ and $B$ denote an admissible control of the player $p_{j}$ and an admissible strategy of the player $e$, respectively.
\end{definition}

\begin{definition}
If
\begin{equation}
G_{1}(\hat{A}_{j})=\mu= G_{2}(\hat{B}),
\end{equation}
then $\mu$ is called value of the game.  
\end{definition}

\begin{lemma}\label{lem3}\cite {Ibragimov 2005} 
Let $H(e_{0},r)$ and $H(p_{j0},R_{j}), e_{0}\neq p_{j0}, \ j\in J,$ be infinitely many balls. Let $q_{0}\neq 0\in l_{2}$ be such that  $\left\langle e_{0}-p_{j0} ,  q_{0} \right\rangle \geq 0 , $ for all $j\in J.$ Define the set
\begin{equation} \label{value}
\displaystyle X_{j}  = 
 \left\{z \in l_{2}: 2\left\langle e_{0}-p_{j0},z
\right\rangle \leq R_{j}^2 - r^2 +\left\|e_{0}\right\|^{2}-\left\|p_{j0}\right\|^{2}\right\},
\end{equation}
then the following statements hold:
\begin{itemize}
\item[1.] If $ \displaystyle H(e_{0},r) \subset \bigcup_{j \in J}H(p_{j0},R_{j}),$ then $
\displaystyle H(e_{0},r) \subset \bigcup_{j \in J}X_{j}.$
\item[2.] If $\varepsilon \in (0,R_{0})$ and $\inf_{j\in J}R_{j}= R_{0} > 0,$ then the ball $H(e_{0},r)$ is not a subset of $\bigcup_{j\in J}H(p_{j0},R_{j}-\varepsilon)$ and there exist $\bar{e}\in S(e_{0},r)$ such that $\left|\left|\bar{e}-p_{j0}\right|\right|\geq R_{j}.$
\end{itemize} 
\end{lemma}

\setcounter{theorem}{0}
\begin{theorem}\label{TRM3}
Let $q_{0}\in l_{2}$ be such that  $\left\langle e_{0}-p_{j0},  q_{0} \right\rangle \geq 0 , $ for all $j\in J$ then the number defined by 
\begin{equation}\label{GV}
\mu = \inf\left\{\delta \geq 0: B\left(e_{0},\beta\sqrt{\theta}\right)
\subset\bigcup_{j\in J}B\left(p_{j0},\alpha_{j}\theta + \delta\right)\right\}
\end{equation}
 is the value of the game $G^{\ast}$.
\end{theorem}
\begin{proof}
Let the players $g_{j}$ denote the dummy pursuers whose motions are described by
$$
\frac{dg_{j}}{d\tau} = \omega_{j}(\tau), \  g_{j}(0) = p_{j0},
$$
and let the control functions $\omega_{j}(\tau)$ be such that 
$ \Vert \omega_{j}(\tau) \Vert \leq \bar{\alpha}_{j}.$\\
Let $g_{j}$ apply the strategy defined by
\begin{equation}\label{DM}
\omega_{j}(\tau)  = \left\{\begin{array}{ll}
\frac{e_{0} - p_{j0}}{\vartheta} + \int_{0}^{\vartheta}\frac{b(\tau)}{\vartheta}d\tau, & 0 \le \tau \le \vartheta \\ \\
0,   &  \vartheta < \tau \leq \theta.  
\end{array}\right. 
\end{equation}
The admissibility of this strategy can be established in a similar way we established the admissibility of the strategy (\ref{JJJ}).
In view of (\ref{DM}), we define the functions $A_{j}(\cdot)$ as the strategies of the players $p_{j}$ as follows: 
\begin{equation}\label{RP}
A_{j}(\tau)= \frac{\alpha_{j}}{\bar{\alpha}_{j}}\omega_{j}(\tau), \ 0\leq \tau \leq \theta ,
\end{equation}
where $\bar{\alpha}_{j} = \alpha_{j} + \frac{\mu}{\theta}$ (which can be shown to be admissible).\\
The number $\mu$ defined by (\ref{GV}) is the value of the game $G^{*}$ if the following inequality holds:
\begin{equation} \label{V1}
\sup_{b(\cdot)}K(\theta)\leq \mu \leq \inf_{a_{j}(\cdot)}K(\theta).
\end{equation} 
To establish this, we first show that the left-hand side of inequality (\ref{V1}) holds. To this end, by (\ref{GV}), we have 
$$
B\left(e_{0},\beta\sqrt{\theta}\right)
\subset\bigcup_{j\in J}B\left(p_{j0},\alpha_{j}\theta + \mu\right).
$$
Using this and the hypothesis of Theorem \ref{TRM3}, namely, $\left\langle e_{0}-p_{j0},q_{0}\right\rangle\geq0$ for all $j\in J$, it follows from Lemma (\ref{lem3})(1) that
$$
\displaystyle B(e_{0},r) \subset \bigcup_{j \in J}X_{j},
$$ 
with $r=\beta\sqrt{\theta}, \ R_{j}=\alpha_{j}\theta+\mu.$ This implies that the point $e(\theta)\in B(e_{0},\beta\sqrt{\theta})$ belongs to the half-space $X_{n}$ for some $n\in J$. By Theorem (\ref{TRM1}), if the players $d_{j}$ use the strategies (\ref{DM}), then $e(\theta)=d_{n}(\theta)$. Consequently, if the real pursuers use the strategies (\ref{RP}), then
$$
\Vert e(\theta)-p_{n}(\theta)\Vert\leq\mu.
$$
Indeed,
\begin{eqnarray}\label{VG1}
\Vert e(\theta)-p_{n}(\theta)\Vert &=& \Vert d_{n}(\theta)-p_{n}(\theta)\Vert \nonumber\\
&=& \left\Vert p_{n0}+\int_{0}^{\theta}\omega_{n}(\tau)d\tau-p_{n0}-\int_{0}^{\theta}
A_{n}(\tau)d\tau\right\Vert \nonumber\\
&=& \left\Vert \int_{0}^{\theta}\omega_{n}(\tau)d\tau-\int_{0}^{\theta}\frac{\alpha_{n}}{\bar{\alpha}_{n}}\omega_{n}(\tau)d\tau\right\Vert \nonumber\\
&\leq&  \frac{\bar{\alpha}_{n}-\alpha_{n}}{\bar{\alpha}_{n}}\int_{0}^{\theta}\Vert\omega_{n}(\tau)\Vert d\tau 
\leq \left( \bar{\alpha}_{n}-\alpha_{n}\right)\theta \nonumber\\
&= & \mu .\nonumber
\end{eqnarray}
It follows that $$ \inf_{j\in J}\Vert e(\theta)-p_{j}(\theta)\Vert \leq \mu, $$ as such $$ \sup_{b(\cdot)}\inf_{j\in J}\Vert e(\theta)-p_{j}(\theta)\Vert \leq \mu .$$
This proves the left-hand inequality in (\ref{V1}). Next, we show that there exists a strategy for the player $e$ that guarantees 
\begin{equation}\label{VG2}
\inf_{a_{j}(\cdot)}\inf_{j\in J}\Vert e(\theta)-p_{j}(\theta)\Vert \geq \mu ,
\end{equation}
where $a_{j}(\cdot)=(a_{1}(\cdot),a_{2}(\cdot),\dots)$ are arbitrary admissible controls of the players $p_{j}$.
\\
Assume that the player $e$ employs the strategy
\begin{equation}\label{VG3}
\hat{B}(\tau)=\frac{\beta}{\sqrt{\theta}}\bar{\varrho}, \ \ 0\leq \tau \leq\theta,
\end{equation}
where $\bar{\varrho}=\frac{\bar{e}-e_{0}}{\Vert \bar{e}-e_{0}\Vert}$ and $ \bar{e}\in S(e_{0},\beta\sqrt{\theta})$ i.e., $\Vert \bar{e}-e_{0} \Vert = \beta\sqrt{\theta},$  \\
The above strategy is admissible since 
\begin{eqnarray}
 \int_{0}^{\theta}\Vert\hat{B}(\tau)\Vert^{2} d\tau  
 &=&  \int_{0}^{\theta}\left\Vert\frac{\beta}{\sqrt{\theta}}\bar{\varrho}\right\Vert^{2} d\tau 
 =  \beta^{2}. \nonumber
\end{eqnarray}
Now suppose that the player $e$ employs strategy (\ref{VG3}), we show $e(\theta)=\bar{e}$. Indeed, in view of (\ref{J6}) and the condition $\bar{e}\in S(e_{0}, \beta\sqrt{\theta})$ that is, $\Vert \bar{e}-e_{0} \Vert = \beta\sqrt{\theta},$ we have
\begin{eqnarray} \label{VG4}
 e(\theta)  
 &=& e_{0}+ \int_{0}^{\theta}\hat{B}(\tau)d\tau    \nonumber\\
&=&  e_{0}+ \int_{0}^{\theta}\frac{\beta}{\sqrt{\theta}}\bar{\varrho}d\tau 
\nonumber\\
&=&  e_{0}+ \bar{\varrho}\beta\sqrt{\theta} = \bar{e} . \nonumber
\end{eqnarray}
If $\mu=0$, then inequality (\ref{VG2}) holds trivially for any admissible control of the player $e$. Now suppose that $\mu>0$. Then, by the definition of $\mu$ in (\ref{GV}), for any $\varepsilon>0$, the sets 
$$\bigcup_{j\in J}B(p_{j0},\alpha_{j}\theta-\varepsilon)$$ does not contain the ball $B(e_{0},\beta\sqrt{\theta}).$ Then by Lemma (\ref{lem3})(number (2)), there exists a point $\bar{e}\in S(e_{0},\beta\sqrt{\theta})$ such that 
\begin{equation}\label{VG5}
\left|\left|\bar{e}-p_{j0}\right|\right|\geq \alpha_{j}\theta+\mu,
\end{equation}
for all $j\in J$.
By (\ref{Domain p}) and (\ref{VG5}), we have, for all $j\in J$, 
\begin{eqnarray}
\Vert e(\theta)-p_{j}(\theta)\Vert
&=& \Vert \bar{e}-p_{j}(\theta)\Vert \nonumber\\
&=& \Vert \bar{e}-p_{j0}+p_{j0}-p_{j}(\theta)\Vert \nonumber\\
&\geq & \Vert \bar{e}-p_{j0}\Vert-\Vert p_{j0}- p_{j}(\theta)\Vert \nonumber\\
&\geq & \alpha_{j}\theta+\mu-\alpha_{j}\theta= \mu .\nonumber
\end{eqnarray}
As such 
$$
\inf_{j\in J}\Vert e(\theta)-p_{j}(\theta)\Vert \geq \mu .
$$
Hence, for any admissible control $a_{j}(\tau)$ of the players $p_{j},$
$$
\inf_{a_{j}(\cdot)}\inf_{j\in J}\Vert e(\theta)-p_{j}(\theta)\Vert \geq \mu .
$$
This completes the proof of the theorem.
\end{proof}

\section{Conclusion Remark}
The game model considered in this paper investigates a pursuit-evasion differential game under prescribed control constraints and game dynamics. Sufficient conditions for successful pursuit and successful evasion were established, leading to a complete characterization of the conditions under which capture or escape can be guaranteed. Furthermore, optimal strategies for the players were constructed and rigorously justified. Based on these results, an explicit expression for the value of the game was derived, providing a quantitative measure of the outcome attainable under optimal play by both players. The obtained results contribute to the theory of differential games by linking the solvability of pursuit and evasion problems with the determination of value of the game and provide a framework for the analysis of more general multi-agent pursuit-evasion scenarios. 

\section*{Availability of data and materials}
No data are associated with this manuscript.

\section*{Conflict of interest}
The authors declare that they have no competing interest.



\begin{thebibliography}{99}

\bibitem{Alphern 2011}
 Alphern, S., Fokkink, R., Timmer, M., Cases, J.: Ambush frequency should increase over time during optimal predator search for prey. Journal of Royal society interface, 8(64), 1665-1672, (2011). 

\bibitem{A. J. 2024}
Badakaya, A. J., Tsoho, S. M., Salimi, M.: On Some L-Catch Pursuit Differential Games With Differential Players' Dynamic Equation. Differential Equation and Dynamical System. Doi:10:1007/s12591-023-00673-8, (2024). 

\bibitem{A. J. 2022}
Badakaya, A. J., Halliru, A. S., Adamu, J., Kiri, A.: A differential game of pursuit-evasion with constrained players' energy. Data Analytic and Applied Mathematics. 3(1), 042-051. Doi:10:15282/daam.v3i1.7617, (2022). 

\bibitem{Berkovit 1985}
Berkovitz, L. D.: Differential games of generalized pursuit and evasion. SIAM Journal on Control and Optimization, (1985). 

\bibitem{Basar 1999}
Basar, T., Olsder, G. J.: Dynamic Non cooperative Game Theory. SIAM, vol.23, (1999).  


\bibitem{E. Garcia 2020}
Garcia, E., Casbeer, D. W., Pochter, M.: Optimal strategies for a class of multi-player reach-avoid differential game in 3D space. IEEE Robotics Autom. Leff. 5, 4257-4264. Doi:10:1109/ira.2020.2994023, (2020). 


\bibitem{Ibragimov 2005}
Ibragimov, G. I.: Optimal pursuit with countably many pursuers
and one evader. Differential Equations, 41(5) pp.
627-635, (2005).

\bibitem{Ibragimov 2009}
Ibragimov, G. I and Salimi, M.  "Pursuit-Evasion Differential Game
with Many Inertial Players", Mathematical Problems in Engineering,
doi:10.1155/2009/653723, (2009).

\bibitem{I. Ibragimov 2025}
Ibragimov, G. I., Inomiddinov, S., Kurbonbekova, O., Pansera, B. A., Khodjimetov, A.: Differential Game of Multiple Pursuers and One Evader With Integral Constraints of Special Form. Journal of Dynamics and Games, Vol. 14, 2026, 72-82, doi.10.3934/jdg.2025023, (2025).

\bibitem{Ibragimov 2023}
Ibragimov, G. I., Salleh, Y., Alias, I. A.: Evasion from several pursuer in the game  with coordinates-wise Integral Constraints. Dyn. Games Appl. 13, 819-842. Doi:10:1007/s13235-022-00475-7, (2023).


\bibitem{Ibragimov 2025}
Ibragimov, G. I. Kuchkanova, S., Ibragimov, A., Pansera, B. A.: Multiple capture in a differential game with mixed constraints on controls of players. Quality and Quantity. Doi:10:1007/s11135-025-02198-4, (2025).

\bibitem{Isaacs1965}
Isaacs, R.: Differential Games. John Wiley \& Sons, New York, NY, USA, (1965).

\bibitem{Jang 2005}
Jang, J. S., Tomlin, C. J.: Control Strategies in multi-player pursuit and evasion game. AIAA, vol.6239, 15-18, (2005).  

\bibitem{Kazimirova 2024}
Kazimirova, R., Ibragimov, G. I., Pansera, B. A., Ibragimov, A.: Multi-pursuer and one evader evasion differential games with integral constraints for an infinite system of Binary differential equation. Mathematics, 12, 1183, doi:10.3390/math/2081183, (2024). 

\bibitem{Marz 1972}
Marz, A. W.: A game of two identical cars. Journal of optimization theory and applications, 9(5), 342-343, (1972).  

\bibitem{Morrow 1994}
Morrow, J. D.: Game Theory for Political Scientists, Princeton University Press Princeton, NJ, (1994). 

\bibitem{Rilwan 2023}
Rilwan, J., Fotia, P., Farrara, M.: On Game Value of a Differential Game Problem With Gronwall-type Constraints on Players Controls. Decision in Economics and Finance, doi:10.1007/s10203-023-00389-y, (2023).

\bibitem{J. Rilwan 2023}
Rilwan, J., Farrara, M., Badakaya, A. J., Pansera, B. A.: On Pursuit and Evasion Game Problem With Gronwall-type Constraints. Quality and Quantity, doi:10.1007/s11135-023-01616-9, (2023).

\bibitem{Salimi 2015}
Salimi, M. Ibragimov G.I., Stefen, S. and Somayeh, S.: On a fixed duration Pursuit differential game with geometric and integral constraints, Dyn Games Appl, doi.org/10.1007/s 13235-015-0161-3, (2015).

\bibitem{Salimi 2019}
Salimi, M. and Ferrara, M.: Differential Game of Optimal Pursuit of one Evader by Many Pursuers", International Journal of Game Theory, 48, 481-491, doi:10.1007/s00182-018-0638-6, (2019).

\bibitem{B. Samatov 2023}
Samatov, B. T., Ibragimov, G. I., Juraev, B., Ferrara, M.: On the Lifeline Game of the Inertial Players with Integral and Geometric Constraints. Mathematics, 11, 4209. doi.10.3390/math11194209, (2023).

\bibitem{B. Samatov 2020}
Samatov, B. T., Ibragimov, G. I., Khodijibayewa, I. V.: Pursuit-evasion differential game with Gronwall type constraints on controls. Ural Math. Journal. 6, 95-107. Doi:10:15826/umj.2020.2.010, (2020).

\bibitem{Yeung 2006}
Yeung, D. W. K., Petrosjan, L. A. : Cooperative Stochastic Differential games. Springer Science and Business Media, (2006). 
\end{thebibliography}
\end{document}